\documentclass[11pt,a4paper]{article}
\usepackage{amsmath,amssymb,amsthm}
\usepackage{verbatim}
\allowdisplaybreaks[1]
\newtheorem{theorem}{Theorem}[section]
\newtheorem{lemma}[theorem]{Lemma}
\newtheorem{corollary}[theorem]{Corollary}

\newtheorem{definition}[theorem]{Definition}
\newtheorem{proposition}[theorem]{Proposition}
\newtheorem{example}[theorem]{Example}
\newtheorem{remark}[theorem]{Remark}
\numberwithin{equation}{section}
\newcommand{\udim}{\overline{\dim}}

\newcommand{\R}{\mathbb{R}}
\newcommand{\N}{\mathbb{N}}
\renewcommand{\dh}{\dim_{\rm {H}}}
\newcommand{\db}{\dim_{\rm {B}}}

\newcommand{\dub}{{\overline\dim}_{\rm {B}}}
\newcommand{\dui}{{\overline{\dim}}_{\theta}}
  
\newcommand{\das}{\dim_{\rm {A}}}
\newcommand{\phirs}[2]{\phi_{#1}^{#2}}

\newcommand{\Cs}[2]{C_{#1}^{\,#2}}

\newcommand{\be}{\begin{equation}}
\newcommand{\ee}{\end{equation}}

\title{A capacity approach to subsequence selection for fractal dimensions}
\author{Kenneth Falconer and Yuyang Liu}
\date{}
\begin{document}
\maketitle

\begin{abstract}
\noindent For various definitions of fractal dimension that are finitely stable, including upper box dimension, upper intermediate dimensions, the Assouad spectrum and dimension profiles, we introduce a method using capacities with respect to appropriate kernels to show that, given a compact subset $E\subset \R^n$,  there exists a convergent sequence of points in $E$ that has the same dimension as $E$ itself. We also construct convergent sequences in $E$ of all smaller dimensions which can be presented in a nested manner. Moreover, for many sets it is possible for a sequence to witness the dimension of $E$ for many definitions of dimension simultaneously, for example  a self-affine set $E$ contains a single convergent sequence that has the same spectrum of intermediate dimension values as $E$ itself.
\end{abstract}

\section{Introduction}
There are now many different types of fractal dimension which reflect differing aspects of the structure of a set. For a given dimension and a set $E$, natural questions include which subsets of  $E$ retain the dimension of  $E$ and whether $E$ contains subsets of all smaller dimension values. For example, by the classical results of Besicovitch \cite{Bes} and Rogers \cite{Rog} for Hausdorff dimension and Joyce and Preiss \cite{JP}  for packing dimension, Borel or Analytic sets contain compact subsets of all smaller dimensions. On the other hand, Feng, Wen and Wu \cite{Feng} constructed a subset of $[0,1]$ of lower box dimension $s>0$ such that every subset has lower box dimension either $s$ or 0.  

Here we consider the question of whether a set $E \subset \R^n$ contains a convergent sequence of the same dimension as $E$, a property we refer to as the `sequence property', and also whether it contains a convergent sequence of each smaller dimension, the `strong sequence property'. Clearly this is not possible for Hausdorff or packing dimensions or other definitions of dimension for which countable sets have dimension 0.  We study these questions for upper box dimension, box-dimension profiles (related to the almost sure box dimensions of projections), upper intermediate dimension and their dimension profiles and the Assouad spectrum. These dimensions have the common feature that they may, in different ways, be expressed in terms of capacities with respect to certain kernels. 

Dimension profiles were introduced in \cite{FH,FH2} to provide a family of dimensions such that for $0\leq m\leq n$, $\dub^m E$ is the upper box dimension of the projections of  $E \subset \R^n$ onto $V$ for almost all $m$-dimensional subspaces $V$ of  $\R^n$. Subsequently the profiles $\dub^m$ were expressed more conveniently in terms of capacities with respect to certain kernels \cite{FalCap,Fal4}. The particular case $\dub^n E$ is just the upper box dimension of $E\subset \R^n$. The definition extends in a natural way to any real number $1<m\leq n$ where, for non-integer $m$, $\dub^m$ provides further information about the  dimension of the exceptional set of projection directions.  

Intermediate dimensions $\overline{\dim}_\theta $ were introduced \cite{FFK} to provide a spectrum of dimensions that interpolate between Hausdorff dimension by restricting the covers in the definitions to sets with diameters in the range $\delta$ to $\delta^{1/\theta}$ for arbitraily small $\delta$. Intermediate dimensions were expressed in terms of capacities in \cite{BFF} with intermediate dimension profiles introduced at the same time to characterise the intermediate dimensions of projections of sets onto subspaces. 

Assouad dimension, see \cite{Fra}, is a local form of box dimension that provides information on the most concentrated parts of a set. The Assouad spectrum $\das^\theta \ (0<\theta<1)$,  introduced in \cite{FY}, provides finer local information. This spectrum of dimensions  interpolates between upper box dimension and Assouad dimension. 

Precise definitions and relevant properties of these dimensions  are given in the sections below. 

The main thrust of the paper is to use a common capacity method to show that, for such dimension definitions $\dim$, every compact $E\subset \R^n$ contains a convergent sequence $(a_i)$  with $\dim (a_i)= t$  for each $t\in (0, \dim E]$. To achieve this, we first locate a `dimension point' $x\in E$  such that $\dim (E\cap B(x,r)) = \dim E$ for all $r>0$; such an $x$ will be the limit of the sequences to be constructed. Then, for decreasing values of $r$, we note that $E\cap B(x,r)$ can be approximated by finite subsets with little decrease in capacity, with the aggregate of these finite sets yielding a sequence $(a_i)$ with $\dim (a_i)= \dim E$. For  smaller  $t \in (0, \dim E)$ we select finite sets from neighbourhoods of $x$ and remove points from each set until its capacity first crosses a fixed threshold. The aggregate of the remaining points give a sequence  $(a_i)$ with 
$\dim (a_i)=t$.

As an extension of these constructions we show that such sequences may be defined in a nested manner to form a continuum $\{(a_{i\in I(t)}): 0< t \leq \dim E\}$ of subsequences of $E$, with $\dim (a_{i\in I(t)}) = t$  and such that $(a_{i\in I(t)})$ is a subsequence of $(a_{i\in I(t)})$ if $0<t< u \leq \dim E$. (Here the $I(t) \subset\N$ index the subsequences.)

In the final section we consider when a single sequence can witness several or many definitions of dimension simultaneously. For example, for  upper intermediate dimension $\overline{\dim}_{\theta}\ (0<\theta \leq 1)$, if  $E\subset \R^n$ is a self-similar or self-affine set, there is a sequence $(a_k) \subset E$ such that $\overline{\dim}_{\theta}(a_k)= \overline{\dim}_{\theta}E$ for all $\theta\in (0,1]$. 

Sequence and strong sequence properties have been considered in various contexts using direct rather than capacity arguments. Ivanov studied the possible lower and upper box dimensions of closed subsets of doubling metric spaces\cite{Iva2023, Iva2019}. In particular, for a compact metric space with box dimension $a$, there are subsets having any given upper box dimension in $[0,a]$ and  with lower box dimension zero. He also gave an example showing that prescribed lower and upper box dimensions cannot always be realised simultaneously for lower box dimensions other than $0$.
Chen, Wu and Wu \cite{CWW} established the strong sequence property for Assouad dimension in a doubling metric space by a direct approach.  In an earlier paper \cite{FL} we gave direct proofs for the sequence property for upper box dimension, upper intermediate and Assouad dimension and the Assouad dimension in appropriate metric spaces.

Most of our results here are for subsets of Euclidean spaces to enable convenient use of capacities, though some results are valid in more general metric spaces.

\section{General background}
In this section we record some general properties that we will need. Here we work in a general (non-empty) metric space $(X,d)$, though in subsequent sections we will usually specialise to $\R^n$.  Firstly we note some general features of fractal dimensions that we will refer to, in particular that each set $E$  has a dimension point. Secondly we review notions of energy and capacity with respect to certain kernels and consider approximation of the energy and capacity of a set by those of a finite subset.

\subsection{General properties of dimensions }

With  $(X,d)$ a metric space we consider dimension functions $\dim: {\sf P}(X)\to [0,\infty]$, where ${\sf P}(X)$ is the power set of $X$. In some settings   $\dim$ need only be defined on a subclass of ${\sf P}(X)$, for example the bounded sets or perhaps Borel or analytic sets. 

There are a number of natural properties that a dimension function $\dim$ may or may not have. In particular for $A,B, A_i \subset X$,
\medskip

(1)  \textbf{Monotonicity:} $\dim$ is \textit{monotone} if $A\subset B$ implies that $\dim A \leq \dim B$,
\medskip

(2)    \textbf{Finite sets:} $\dim$ has the  \textit{finite sets} property if $\dim A =0$ whenever $A$ is finite,
\medskip

(3)    \textbf{Finite stability:} $\dim$ is  \textit{finitely stable} if $\dim(A\cup B) = \max \{\dim A,\dim B\}$,
\medskip

(4)    \textbf{Countable stability:} $\dim$ is  \textit{countably stable} if $\dim(\bigcup_i A_i) = \sup_i \dim A_i$ for all finite or countable collections of sets $\{A_i\}_i$.
\medskip

\noindent Note that if a dimension is finitely stable and has the finite sets property then the dimension of a set is unchanged on adding or removing a finite set of points. In particular:
\smallskip
\be\label{findiff}
\text{ (i)} \dim (A\cup F) = \max\{\dim A, \dim F\} =  \dim A\quad\text{ if } F\text { is finite, }
  \ee
\be\label{cutseq}
\text{ (ii) For a sequence } \dim (a_k)_{k=1}^\infty = \dim (a_k)_{k=k_0}^\infty\quad\text{  for all }k_0 \in \mathbb{N}.
\ee

All the dimensions that we consider in this paper will be monotone, finitely stable and have the finite sets property, so \eqref{findiff} and  \eqref{cutseq} will hold. Further frequently considered attributes, such as Lipschitz or bi-Lipschitz stability and the open set property, are not pertinent to this paper.   Most well-known dimensions, except lower dimension and its relatives, are monotonic and have the finite set property. Most are finitely stable, though lower box dimension is not. However, whilst Hausdorff and packing dimensions are countably stable, many other definitions of dimension fail to be so, including upper box dimension, intermediate dimensions, Assouad dimension and related definitions, see \cite{Fal,FZ,Fra} for discussions of these dimensions and their basic properties. 

Further properties that a dimension may have are the sequence property and the strong sequence property, which are the main topics of this paper. Note that when we write $(a_k)$ for a sequence we assume that the index $k$ runs through the natural numbers $\mathbb{N}$ unless indicated otherwise. We also write  $(a_k) \subset E$ to mean the set $\{a_k: k\in \mathbb{N}\} \subset E$.
\medskip

\begin{definition} {\rm{(Sequence property)}} A dimension $\dim$ on a metric space $(X,d)$ satisfies the \emph{sequence property}  if for every non-empty compact $E\subset X$ with $\dim E >0$ there is an $x\in E$ and a convergent sequence $(a_k) \subset E$ with $a_k \to x$ such that  $\dim(a_k)= \dim E$.
\end{definition} 

We will also be interested in the strong sequence property relating to sequences with smaller dimensions.

\begin{definition} {\rm{(Strong sequence property)}} A dimension $\dim$ on a metric space $(X,d)$ satisfies the \emph{strong sequence property}  if for every non-empty compact $E\subset X$ and $t$ with $0<t \leq \dim E$ there is an $x\in E$ and a convergent sequence $(a_k) \subset E$ with $a_k \to x$ such that  $\dim(a_k)= t$.
\end{definition} 

Note that for finitely stable and monotone dim, every convergent sequence $(a_k)\subset \R$ with $a_k \to x$ contains a monotonic sequence convergent to $x$, so if $E\subset \R$ satisfies the sequence (or strong sequence) property, we may take $(a_k)$ to be monotonic.

An obvious observation is that the sequence property fails for dimensions that are countably stable.

\begin{remark}
Let $\dim$ be a definition of dimension that is countably stable and has the finite sets property. Then $\dim$ does not have the sequence property, since $\dim(a_k) = 0$ for every sequence $(a_k)$. In particular, Hausdorff and packing dimension do not have the sequence property. 
\end{remark}

The sequence property typically fails for dimensions that are not finitely stable. 

\begin{remark}
Let $\dim$ be a dimension satisfying \eqref{cutseq} and suppose there are disjoint compact sets $E_1,E_2\subset X$ such that 
\be\label{notfinstab}
\max \{\dim E_1, \dim E_2\}<\dim(E_1\cup E_2).
\ee
Then the sequence property fails by considering $E = E_1\cup E_2$. For since $E_1$ and $E_2$ are separated by a positive distance, any sequence $(a_k)$ in $E$ with $a_k\to x\in E$  must, for some $k_0$,  satisfy $a_k \in E_i$  for all $k \geq k_0$ for either $i=1$ or $i=2$.
Thus $\dim (a_k)_{k=1}^\infty = \dim (a_k)_{k=k_0}^\infty\leq \dim E_i<\dim E$.
\end{remark}

For example, lower box dimension does not satisfy the sequence property. It is not finitely stable, since disjoint compact sets $E_1,E_2\subset \mathbb{R}$ may be constructed satisfying  \eqref{notfinstab}, see for example \cite[Proposition 5.5(ii)]{Banaji}.

In the forthcoming sections we will establish that various definitions of dimensions have the sequence property and the strong sequence property. The following  simple localisation property lemma exhibits a point $x \in E$ such that every ball centred at $x$ intersects $E$ in a set of full dimension. Such an $x$ will typically be the limit point of the sequences sought.                                        

Throughout, $B(x,r)$ will denote the closed ball of centre $x$ and radius $r$ with $B^o(x,r)$ the corresponding open ball. For $E\subset X$ we write 
$|E| = \sup_{x,y\in E} d(x,y)$ for the \emph{diameter} of $E$.

\begin{lemma}\label{fullballpoint}
Let $(X,d)$ be a metric space and let $E\subset X$ be non-empty and compact. Let $\dim$ be a finitely stable dimension on subsets of X. Then there exists at least one point $x\in E$ such that
for all $r>0$,
\[\label{dimpt}
\dim (E\cap B(x,r))= \dim E.  
\]
Such a point $x\in E$ is termed a \emph{dimension point}.
\end{lemma}

\begin{proof}
Suppose that for all $x\in E$ there exists
$r_x>0$ with 
\begin{equation} \label{eq1}
\dim(E\cap B(x,r_x))<\dim E.
\end{equation}
The family $\{B^o(x,r_x):x\in E\}$ is an open cover of $E$, so by compactness there exist finitely many points
$x_1,\dots,x_m\in E$ such that
\[
E\ = \ E \cap\bigcup_{i=1}^m \bigl(B(x_i,r_{x_i})\bigr)=\bigcup_{i=1}^m \bigl(E\cap B(x_i,r_{x_i})\bigr).
\]
By finite stability and \eqref{eq1},
\[
\dim E=\max_{1\le i\le m}\dim\bigl(E\cap B(x_i,r_{x_i})\bigr)<\dim E,
\]
a contradiction that yields the conclusion
\end{proof}

Thus for a finitely stable dimension, every compact set has at least one dimension point and often many such points.

\subsection{Capacity}

The notions of energy and capacity, originating in classical potential theory, provide a framework for investigating the geometric properties of sets. Let $(X,d)$ be a metric space and let $\phi:X\times X\to[0,\infty)$ be a positive, bounded and continuous kernel (the following notions may be valid for more general kernels, but this class is enough for our purposes). We write $\mathcal P(E)$ for the Borel probability measures supported on $E\subset X$. For $\mu\in \mathcal P(E) $ the \emph{energy } of $\mu$ is defined by
\be\label{energy}
I(\mu)=\iint_{E\times E}\phi(x,y)\,d\mu(x)\,d\mu(y).
\ee
The corresponding \emph{capacity} of $E$ is given by
\be\label{cap}
C(E)=\left(\inf_{\mu\in\mathcal P(E)}I(\mu)\right)^{-1}.
\ee
For a general bounded set $E$ we define $C(E)$ to be the capacity of its closure.
For our class of bounded kernels $0<C(E)<\infty$ for all compact $E$. A measure $\mu\in\mathcal P(E)$ for which $I(\mu)$ attains its infimum  is termed an \emph{equilibrium measure}. 

As we shall see,  appropriately chosen families of kernels enable  various notions of fractal dimension to be characterised by capacities.

By considering energies $I(\mu)$ it is easily seen that $C(E)$ is monotonic, i.e. if $A\subset B$ then $C(A) \leq C( B)$. Moreover, if $E$ is finite consisting of $k$ distinct points $\{x_i\}_{i=1}^k$ and $\mu\in\mathcal{P}(E)$, then by Cauchy's inequality $1/k\leq  \sum_{i=1}^k \mu(x_i)^2 \leq I(\mu)/M$ for all $r>0$, where $M = \inf\{\phi(x,y): x=y\}$.

Capacities of the form \eqref{cap} are subadditive, that is for $A,B\subset \R^n$ 
\be\label{subadd} 
C(A\cup B)\leq C(A)+C(B);
\ee
this follows by direct calculation from \eqref{energy} or see, for example, \cite[Section 3.6]{DP}. Moreover, taking logs and dividing by $-\log r$ for $r\in (0,1)$,
\be\label{logC}
 \frac{\log C(A\cup B)}{-\log r}\leq \max\bigg\{\frac{\log C(A)}{-\log r},\frac{\log C(B)}{-\log r}\bigg\}+\frac{\log  2}{-\log r}.
\ee

A key to the construction of our sequences is the approximation of capacities of sets by capacities of finite subsets.

\begin{lemma}[Finite approximation of capacity]
\label{finiteapprox}
Let $(X,d)$ be a metric space and
let $\phi:X\times X\to[0,\infty)$ be a continuous positive bounded
kernel on $X$. Let $E$ be a non-empty compact subset of $X$. With capacity defined as  in \eqref{cap} and $\lambda \in(0,1)$ there exists a finite set $P\subset E$ such that
$$C(P)\geq\lambda C(E)>0.$$
\end{lemma}

\begin{proof}
Recall that for the kernels considered  $C(E)>0.$ Let $\lambda'  \in (\lambda,1)$. Then there exists a
measure $\mu\in\mathcal P(E)$ such that  
\[
I(\mu) \leq \frac{1}{\lambda'C(E)}.
\]
Since $E$ is compact and $\phi$ is continuous,
the energy functional
\[
\mu\mapsto I(\mu)
=\iint \phi(x,y)\,d\mu(x)\,d\mu(y)
\]
is continuous with respect to the weak topology
on $\mathcal P(E)$. 
Finitely supported probability measures
are weakly dense in $\mathcal P(E)$, see \cite[Theorem 6.3]{Par}, so there
exists a finitely supported probability measure
$\nu\in\mathcal P(E)$ satisfying
\[
I(\nu)\leq
\frac{\lambda'}{\lambda}I(\mu)
\leq\frac{1}{\lambda C(E)}.
\]
Taking $P$ to be the support of $\nu$, we obtain
\[
\frac{1}{C(P)}
\leq I(\nu)
\leq\frac{1}{\lambda C(E)},
\]
as required.
\end{proof}

In all that follows we will use kernels on $\R^n$ that are spherically symmetric and translation invariant, so 
$\phi(x,y) = \phi (|x-y|)$ and the kernels may be defined by specifying $\phi(|x|)$.

\section{Upper box dimension and dimension profiles}\label{Sec3}
\subsection{Background}
In this section we work with a class of kernels that enable upper box-counting dimension and dimension profiles to be defined in terms of capacities with respect to these kernels.

\begin{definition}\label{defintdim}
For $m>0$ and $r>0$   let $\phirs{r}{s}$ be the continuous, bounded and symmetric kernel on $\R^n$ given by
\be\label{kerpro}
\phirs{r}{m}(x)=\min\!\Big\{1,\Big(\frac{r}{|x|}\Big)^m\Big\}
\qquad (x\in\R^n).
\ee
\end{definition}
The energy $I_r^m(\mu)$ of a measure $\mu$ and the capacity $\Cs{r}{m}(E)$ of a set $E \subset \R^n$ with respect to $\phirs{r}{m}$ are defined as in \eqref{energy} and \eqref{cap}. We think of $r$ as a scale parameter with $m$ reflecting dimension of the ambient space. 

We recall the definition of upper box-counting dimension subsets of $\R^n$, though the definition emains valid for a metric space. 
\begin{definition}
Let $E\subset \R^n$ be non-empty and bounded. For $r>0$ let
$$ N_r (E)=\{\text{\rm the least number of sets with diameters at most $r$ that can cover $E$}\}. $$
The \emph{upper box-counting} $($or \emph{box} or \emph{Minkowski}$)$ \emph{dimension} $\dub E$ of $E$ is given by 
$$ \dub E=\limsup_{r\to 0}\frac{\log N_r (E)}{-\log r}. $$
\end{definition}
Of course, there is a similar definition of lower box-counting dimension taking the lower limit, but that is of lesser interest when we come to sequence properties, see Remark 2.4.

Many equivalent definitions of upper box dimension may be obtained by taking different forms for $N_r$. For example, the same value is obtained if $N_r (E)$ is the least number of balls centred in $E$ required to cover $E$ or alternatively the maximum number of points in an $r$-separated subset of $E$, see \cite[Chapter 2]{Fal}.  
Of particular interest here is the expression for $\dub E$  in terms of capacities.

\begin{proposition}
Let $E\subset \R^n$ be compact. Then 
\begin{equation*}
\begin{aligned}
\overline{\dim}_{\mathrm B}E
&=\limsup_{r\to0}\frac{\log C_r^n(E)}{-\log r},
\end{aligned}
\end{equation*}
taking $m=n$ in the kernel \eqref{kerpro}.
\end{proposition}
\begin{proof}
This is established in \cite[Corollary 1.5]{FalCap} or \cite[Corollary 2.5]{Fal4}, as a consequence of the bounds
\be\label{equivnc}
c_1C_r^n(E)\leq N_r(E) \leq c_2  \big(1 + \lceil \log_2(|E| /r )\rceil\big) C_r^n(E) \quad (r < |E|)
\ee
for compact $E\subset \R^n$, where $c_1, c_2>0$ depend only on $n$.
\end{proof} 
\noindent It is natural to consider analogous definitions for values of $m$ other than $n$ in the family of kernels \eqref{kerpro}. 

\begin{definition}
Let $m\in (0,\infty)$. The \emph{upper $m$-box dimension profile of} $E$ is defined as
\begin{equation}
\label{boxprofiles}
\begin{aligned}
\overline{\dim}_{\mathrm B}^{\,m}E
&=\limsup_{r\to0}\frac{\log C_r^m(E)}{-\log r}.
\end{aligned}
\end{equation}
\end{definition}
\noindent Thus, taking $m=n$ recovers upper box dimension; indeed $\dub E = \dub^m E$ for all $m\geq n$. The dimensions $\dub^m$ are monotonic, finitely stable by \eqref{logC} and have the finite set property, so satisfy \eqref{findiff} and \eqref{cutseq}.

When $m$ is an integer the dimension profiles have an important geometrical interpretation relating to the box-dimensions of projections of sets.
For $1\leq m< n$ let $G(n,m)$ be the Grassmanian of $m$-dimensional subspaces of $\mathbb{R}^n$ endowed with the natural invariant measure. Let $\pi_V:\mathbb{R}^n\to V$ denote orthogonal projection onto $V\in G(n,m)$. The well-known projection theorem of Marstrand for sets in $\R^2$  \cite{Mar}, extended to higher dimensions by Mattila \cite{Mat,Mat2}, states that for $E$ a Borel set in $\R^n$, $\dh \pi_V E= \min\{m, \dh E\}$ for almost all $V\in G(n,m)$. The analogous projection results for box and packing dimensions are more subtle. For a bounded Borel or analytic $E\subset \R^n$, 
$\dub \pi_V E$ is constant for almost all $V\in G(n,m)$ and is given by the dimension profiles.

\begin{proposition}[\cite{FalCap} Theorem 1.8, \cite{Fal4} Theorem 1.1]  \label{projdim}
Let $E\subset \R^n$ be compact. For integers $1\leq m< n$, $\dub \pi_V E= \dub^m E$ for almost all $V\in G(n,m)$.  
\end{proposition}
The almost sure box-dimensions of the projections may take any value in the range  
\begin{equation}\label{boxbounds} 
\frac{\dub E} {1+ (1/m - 1/n)  \dub E} \leq  \dub^m E \leq \min\{\dub E,m\},
\end{equation}
and examples show that these bounds are sharp, see \cite{FH,Jar}. 

The dimension profiles $\dub^{\,m}E$ may be thought of as the upper box dimension of $E$ that is `observed' when $E$ is viewed from a typical $m$-dimensional subspace. For non-integer $m$ the quantities $\dub^{m}E$ still provide information on the Hausdorff dimension of the exceptional set of $V\in G(n,m)$ for which the box-dimension of the projection differs from the typical value.
The original definition of dimension profiles \cite{FH,FH2,How} was cumbersome and  the definition and properties were reworked in \cite{FalCap,Fal4} in terms of capacities with respect to kernels, the form we use for our applications to sequences.

\subsection{The sequence property for upper box dimension and dimension profiles}\label{spubd}

Lemma \ref{fullballpoint}, definition \eqref{boxprofiles} and a capacity argument 
provide a short derivation of the sequence property. 
\begin{theorem}\label{seqpropbd}
The upper box dimension profiles $\dub^m \ (m>0)$, and in particular the upper box dimension $\dub$, have the sequence property. \end{theorem}

\begin{proof}
Let $E\subset \R^n$ be a compact set with $\dub^m E=s>0$. Let  $x\in E$ be any dimension point for $\dub^m$, there is such a point by Lemma \ref{fullballpoint}, so that
$\overline{\dim}_{\mathrm B}(E\cap B(x,\rho))=s$ for all $\rho>0$.
We choose a sequence of scales and find large separated sets at each scale. 

Set  $E_j=E\cap B(x,2^{-j})$, so that $\overline{\dim}_{\mathrm B}^mE_j=s$ for all $j$. We use the kernels $\phi_r^m$ in \eqref{kerpro} which define the capacities $C_r^m$.
By \eqref{boxprofiles}, for  each $j$ we may choose $0<r_j<2^{-j}$ such that
\be\label{ineq1}
\frac{\log C_{r_j}^m(E_j)}{-\log r_j} >s-\textstyle{\frac1j}. 
\ee
By Lemma \ref{finiteapprox} there is a finite set $P_j\subset E_j$ satisfying
\be\label{ineq2}
C_{r_j}^m(P_j)\geq\tfrac12 C_{r_j}^m(E_j)
\ee
Then $ \bigcup_{j=1}^\infty (P_j\setminus \{x\})$ is a countable subset of $E$ with unique accumulation point $x$, so we may enumerate it as a sequence $(a_k)$; 
since the finite set $P_j\subset B(x,2^{-j})$ it follows that $a_k\to x$.

Using the finite sets property, the monotonicity of capacity, and \eqref{ineq2} and \eqref{ineq1},
$$
\overline{\dim}_{\mathrm B}^m(a_k)
=\overline{\dim}_{\mathrm B}^m((a_k)\cup \{x\})
= \limsup_{r\to 0}\frac{\log C_r^m((a_k)\cup \{x\})}{-\log r}
\ge \limsup_{j\to\infty}\frac{\log C_{r_j}^m(P_j)}{-\log r_j}
\ge s.
$$The opposite inequality $\dub^m(a_k)\le \dub^m E =s$ is immediate from monotonicity.

\end{proof}

Note that the sequence $(a_k)$ produced in Theorem \ref{seqpropbd} may be constructed to converge to any desired dimension point of $E$.

\subsection{The strong sequence property for upper box dimension and dimension profiles}
To derive the strong sequence property we use capacities to construct sequences of given dimensions.

\begin{theorem}\label{ubp}
The upper box dimension profiles $\dub^m \ (m>0)$, and in particular upper box dimension $\dub$, have the strong sequence property.
\end{theorem}  
\begin{proof}
Let $E\subset \R^n$ be a compact set with $\dub^m E=s>0$. Given $t\in (0,s)$ we must find a convergent sequence contained in $E$ of $\dub^m$-dimension equal to $t$ (the case of $t=s$ was  Theorem \ref{seqpropbd}).
By Lemma \ref{fullballpoint} there exists a dimension point $x\in E$.
For each $j$ let
$$
E_j=E \cap B(x,2^{-j}).
$$
so $\dub^m E_j= s$ by \eqref {cutseq}.
By \eqref{boxprofiles} $C_r^m(E_j)r^{t}$ is unbounded as $r\to 0$, so we may choose $r\in(0,2^{-j})$ such that
$r^{t}C_r^m(E_j)>6$.
Applying Lemma \ref{finiteapprox} with $\lambda=1/2$ gives a finite set $H_j\subset E_j$ with
$r^{t}C_r^m(H_j)>3$. 

Note that  
$0<C_r^m(H_j)<\infty$ since $\phi_r^m(x)$ is bounded away from $0$ and $\infty$ on the compact set $E$. Since $\phi_r^m(x) = 1$ if $|x|\leq r$, $C_r^m(\{y\})= 1$ for any singleton $y$.  Moreover, by subadditivity \eqref{subadd},
removing any single point from the finite set $H_j$ reduces $C_r^m(H_j)$ by at most 1, and so reduces 
$\sup_{0<r<1} r^tC_r^m(H_j)$ by at most 1. Thus by repeatedly removing points we may obtain a finite set $P_j \subset H_j$ such that
$$2< \sup_{0<r<1} r^tC_r^m(P_j)\leq 3,$$
that is 
\begin{equation}
\label{pair}
C_r^m(P_j)\leq3r^{-t}\ \ \text{for all }0<r<1
\quad\text{ and }\quad C_{r_j}^m(P_j)>2r_j^{-t}\ \ \text{for some }r_j\in(0,1).
\end{equation}
Since $C_r^m(P_j)= 1$ if $r> 2^{-j+1}$ it follows that $r_j \to 0$. 

Define
$$
P=\bigcup_{j=1}^\infty P_j \setminus \{x\}
$$
Since each $P_j \subset B(x,2^{-j})$ is finite, $P$ has a single accumulation point at $x$, so $P$ may be enumerated as a sequence convergent to $x$.

By monotonicity and \eqref{pair},
$$
2r_j^{-t} <C_{r_j}^m(P_j) \leq C_{r_j}^m(P\cup \{x\}).
$$
By \eqref{boxprofiles}, $\overline{\dim}_{\mathrm B}^{m}P= \overline{\dim}_{\mathrm B}^{m}(P\cup \{x\})\geq t$.

For the opposite inequality, fix $r>0$, and set 
$$
J=\left\lceil\log_2(1/r)\right\rceil,
$$
Since $\bigcup_{j\geq J+1}P_j \subset B(x,2^{-J-1})$ and  $|B(x,2^{-J-1})| \le 2^{-J}\le r$,
finite subadditivity of $C_r^m$ and \eqref{pair} gives
\begin{equation*}
C_r^m(P\cup \{x\}) \le \sum_{j=1}^JC_r^m(P_j)+ C_r^m(B(x,2^{-J-1}))\leq\sum_{j=1}^J 3r^{-t}+1
\leq3Jr^{-t}+1
\end{equation*}
By \eqref{boxprofiles}, $\overline{\dim}_{\mathrm B}^{\,q}P\leq t$.

\end{proof}

We note that the strong sequence property for upper box-counting dimension in a compact metric space was established for by Ivanov \cite{Iva2023} by a direct method, completely different from our capacity approach.

\section{Upper intermediate dimension and dimension profiles}

\subsection{Background}
Intermediate dimensions were introduced  \cite{FFK} for bounded subsets of $\R^n$ to interpolate between Hausdorff dimensions and box dimensions. For $0\leq \theta\leq 1$  the {\it upper $\theta$-intermediate dimension} of a non-empty bounded $E\subset \mathbb{R}^n$ is given by
\begin{align*}
\dui E  =  \inf &\big\{ s\geq 0  :  \mbox{\rm for all $\epsilon >0$ there exists $r_0>0$ s.t. for all  $0<r<r_0$,}\nonumber\\
 & \mbox{ \rm there is a cover $ \{U_i\} $ of $E$ s.t. $r^{1/\theta} \leq  |U_i| \leq r$ and $\sum |U_i|^s \leq \epsilon$}  \big\}
\end{align*}
(by convention $r^{1/0}=0$). The key part of this definition is that coverings of $E$ are limited to sets with diameters in the restricted range $[r^{1/\theta},r]$. The {\it lower  $\theta$-intermediate dimension }$\underline{\dim}_{\theta}E$ is defined in the same way except the conditions are only required to hold for arbitrarily small $r>0$, that is for a sequence of $r$ approaching $0$. However, we do not consider 
$\underline{\dim}_{\theta}E$ further; in a similar manner to lower box dimension it is not finitely stable nor does it satisfy the sequence condition \cite[Proposition 5.5]{Banaji}.

The intermediate dimensions $\overline{\dim}_{\theta}E$  provide a spectrum of dimensions that range from  Hausdorff to box dimensions, that is  $\theta\mapsto \overline{\dim}_{\theta}E$ is non-decreasing for $\theta \in [0,1]$ and
$$\dh E = \overline{\dim}_0 E \leq \overline{\dim}_{\theta}E
\leq \overline{\dim}_{1}E  = \dub E.$$ 
The function $\theta\mapsto \overline{\dim}_{\theta}E$ is continuous on $(0,1]$ but may not be continuous at 0.
The basic properties of intermediate dimensions on $\R^n$ are described in \cite{Banaji,Fal2,FFK} and for $\theta \in (0,1]$ behave more like box dimensions than Hausdorff dimension. 

Upper intermediate dimensions may be defined in terms of capacities with respect to certain kernels.  Indeed, a more general family of kernels lead to the intermediate dimensions of the projection of sets $E \subset \R^n$ onto $m$-dimensional subspaces $V\in G(n,m)$ which a constant value for almost all $V$, see \cite{BFF}. Analogously to the box-dimension profiles of Section \ref{Sec3}, we term these {\it intermediate dimension profiles}. 

\begin{definition}
Fix $\theta\in(0,1]$ and $0<m\leq n$. For $0<r<1$
and $0< s\leq m$, set
\begin{equation*}
\phi_{r,\theta}^{s,m}(x)
=
\begin{cases}
1
    & 0\leq |x|<r\\[2mm]
\displaystyle \left(\frac{r}{|x|}\right)^s
    & r\leq |x|<r^\theta\\[3mm]
\displaystyle \frac{r^{s+\theta(m-s)}}{|x|^m}
    & r^\theta\leq |x|
\end{cases}
\qquad (x\in\mathbb R^n).
\end{equation*}
\end{definition}

The kernel $\phi_{r,\theta}^{s,m}$ is continuous, strictly positive, bounded above by $1$ and decreasing in $|x|$.  Notice that if $\theta =1$ this kernel reduces to \eqref{kerpro} with $\phi_{r,\theta}^{s,m} = \phi_{r}^{m}$ for all $s$. 

The energy $I_{r,\theta}^{s,m}(\mu)$ of a measure $\mu$ and the capacity $C_{r,\theta}^{s,m}(E)$ of a set $E \subset \R^n$ with respect to the kernel $\phi_{r,\theta}^{s,m}$ are defined as in \eqref{energy} and \eqref{cap}.   
 
\begin{lemma}\label{decrease}
Let $0<m\leq n$, $0<\theta<1$, $0<r<1$ and $E\subset \R^n$ be non-empty and bounded. Then
$$
g_E(s):= \limsup_{r \to 0}\frac{\log(C_{r,\theta}^{s,m}(E))}{-\log r}-s
$$
is strictly decreasing and continuous in $s \in [0,m]$, with $g_E(0) \geq 0$ and $g_E(m) \leq 0$. 
\end{lemma}
\begin{proof}
This follows from \cite[Lemma 3.2]{BFF}.
\end{proof}

This enables the following definition.

\begin{definition}
For $0<\theta \leq 1$ and  $0< m \leq n$, we define the \emph{upper $\theta$-intermediate dimension profile} as
\be\label{uiddef}
\overline{\dim}_{\theta}^{m} E
=
\bigg\{
 \mbox{ \rm the unique  $s \in [0,m]$  such that 
$\displaystyle{ \limsup_{r \to 0} \frac{\log C_{r,\theta}^{s,m}(E)}{-\log r} = s}$
}\bigg\}.
\ee
    
\end{definition}
\noindent By \cite[Theorem 5.1]{BFF}, setting $m =n$ we recover the upper intermediate dimension
$$\udim_{\theta}E =\udim_{\theta}^{\,n}E. $$ 

The dimensions $\dub^m$ are monotonic,  finitely stable and have the finite set property, so satisfy \eqref{findiff} and \eqref{cutseq}. These properties are easily established from the definitions, using Lemma \ref{decrease} and \eqref{logC}.

Analogously to Proposition \ref{projdim}, these dimension profiles tell us about the intermediate dimensions of projections of sets.

\begin{proposition}[\cite{BFF} Theorem 1.1]  \label{projdimint}
Let $E\subset \R^n$ be compact and $m$ an integer with $0<\theta \leq 1$ and $1\leq m< n$. Then $\udim_{\theta} \pi_V E= \udim_{\theta}^{\,m}E $ for almost all $V\in G(n,m)$.  
\end{proposition}

\subsection{The sequence property for upper intermediate dimension and profiles}
The proof of the sequence property for these dimensions is similar to that of Proposition \ref{projdim}.

\begin{theorem}\label{imdsp}
The upper $\theta$-intermediate dimension profiles $\dui^m\ (0<m\leq n)$ and upper intermediate dimension $\dui =\dui^n$ have the sequence property on $ \R^n$.
\end{theorem} 

\begin{proof}
Let $E\subset \R^n$ be compact with $\dui^m E=s>0$. Let  $x\in E$ be a dimension point for $\dui^m$  and set  $E_j=E\cap B(x,2^{-j})$, so $\overline{\dim}_{\mathrm B}^mE_j=s$ for all $j$. 
By \eqref{uiddef}, for  each $j$ we may choose $0<r_j<2^{-j}$ such that
\be\label{int1}
\frac{\log C_{r_j,\theta}^{s,m}(E_j)}{-\log r_j}
>s-\textstyle{\frac1j}.
\ee
By Lemma \ref{finiteapprox} there is a finite set $P_j\subset E_j$ satisfying
\be\label{int2}
C_{{r_j},\theta}^{s,m}(P_j)\geq\textstyle{\frac12} C_{{r_j},\theta}^{s,m}(E_j)
\ee
Enumerate $\bigcup_{n=1}^\infty (P_j\setminus \{x\}) \subset E$ as a sequence $(a_k)$; 
since $P_j\subset B(x,2^{-j})$ it follows that $a_k\to x$.

Using \eqref{uiddef},  \eqref{int1}, \eqref{int2} and monotonicity, 
$$
s=\limsup_{r\to 0}\frac{\log C_{r,\theta}^{s,m}(E)}{-\log r}
\geq  \limsup_{r\to 0}\frac{\log C_{r,\theta}^{s,m}((a_k)\cup \{x\})}{-\log r}
\ge \limsup_{j\to\infty}\frac{\log C_{r_j,\theta}^{s,m}(P_j)}{-\log r_j}
\ge s.
$$
Thus $s =\dui^m E = \dui^m (a_k)$.

\end{proof}

Again, the sequence inferred by Theorem \ref{imdsp} may be chosen to converge to any desired dimension point of $E$.

\subsection{Strong sequence property for intermediate dimensions and profiles}
The proof of the strong sequence property has a similar structure to Theorem \ref{ubp} but noting that the dimensions are defined in \eqref{uiddef} by equations in $s$. 

\begin{theorem}\label{ubp2}

The upper $\theta$-intermediate box dimension profiles $\dui^m \ (0<m\leq n)$, and in particular upper intermediate dimension $\dui$, have the strong sequence property.
\end{theorem}  
\begin{proof}
Fix $0<\theta\leq1$ and $m$ such that  $0< m\leq n$. Let $E \subset \R^n$ be a compact set, with $\dui^m{E}=s>0$. Let $0<t<s$. We need to find a convergent sequence $(b_j) \subset E$ such that $\dui^m{(b_j)}=t$.
By Lemma \ref{fullballpoint} there exists a dimension point $x\in E$. 
For each $j$ let $E_j =   E\cap B(x,2^{-j})$ so  $\dui^m{E_j}=s$ by \eqref{cutseq}. Thus by Lemma \ref{decrease}
$$\limsup_{r\to 0}\frac{\log(C_{r,\theta}^{s,m}(E_j ))}{-\log r}-s = 0 \quad\text{so}\quad \limsup_{r\to 0}\frac{\log(C_{r,\theta}^{t,m}(E_j ))}{-\log r}-t > 0.
$$
In particular 
$C_{r,\theta}^{t,m}(E_j)>6r^{-t}$
for arbitrarily small $r$, so we may choose $r\in (0,1)$ such that $r^tC_{r,\theta}^{t,m}(E_j)>6$. We now choose a finite set $H_j  \subset E_j$ using Lemma \ref{finiteapprox} such that $r^tC_{r,\theta}^{t,m}(H_j)>3$.

The rest of the proof proceeds in exactly the same way as that for the upper box dimension profile in Theorem \ref{ubp} from the introduction of $H_j$, working with the capacities $C_{r,\theta}^{t,m}$
to get a countable set $P$ accumulating at $x$ such that 
$$\dui^m P= \limsup_{r\to 0}\frac{\log(C_{r,\theta}^{t,m}(P\cup\{x\}))}{-\log r}=t.$$
\end{proof}

\section{Assouad spectrum}\label{Sec3AS}
\setcounter{equation}{0}
\setcounter{theorem}{0}

\subsection{Background}
Assouad dimension might be thought of as a `local' version of box-dimension in that it depends on the  parts of a set where the box dimension is locally large. 
Assouad dimension was introduced in the late 1970s by Patrice Assouad \cite{Ass} as a tool for studying  Lipschitz-embeddability of sets in Euclidean space. From around 2010 Assouad dimension, and its variants  have been studied in their own right, see \cite{Fra} for a comprehensive account. 

Chen, Wu and Wu \cite{CWW} established the sequence and strong sequence properties for Assouad dimension in $\R^n$ and extended the properties to a doubling metric space using the Assouad embedding theorem. The Assouad spectrum is a variant introduced by Fraser and Yu \cite{FY} that provides more delicate information on the local structure of a set than  by  Assouad dimension alone. Here, for  given $\theta\in(0,1)$, balls of radii $r$ are used to cover sets of the form $E\cap B(x,r^\theta)$. 

In this section, $N_r(F)$ denotes the minimal number of closed balls of radius $r$
needed to cover a set $F$. 

\begin{definition}\label{assspec}
Let  $E\subset \R^n$ be bounded.  The \emph{Assouad spectrum} of $E$ for $\theta\in(0,1)$, is defined by
\begin{align*}
\das^\theta E=\inf\bigg\{& s\ge 0: \text{\rm there exists } C> 0\ \text{\rm such that for all }
0<r<1 \nonumber\\
& \text{\rm and } x\in E, \ 
N_{r}\big(E\cap B(x,r^\theta)\big) \le C\Big(\frac{r^\theta}{r}\Big)^s\bigg\}.
\end{align*}
\end{definition}
\noindent For fixed $\theta\in(0,1)$, $ \das^\theta E$ is monotonic, finitely stable and has the finite sets property. For a given $E\subset \R^n$, $\das^\theta E$ is continuous in   $\theta $, but not necessarily monotonic in   $\theta $, see \cite{Fra}.  It provides a spectrum of dimensions that interpolates between upper box dimension and Assouad dimension.  In particular,  $\lim_{\theta\to 0}\das^\theta E =\dub E$ and $\lim_{\theta\to 1}\das^\theta E =\dim_{\rm qA}  E \leq \dim_{\rm A}  E$, where $\dim_{\rm qA} $ and $\dim_{\rm A} $ denote the quasi-Assouad  and Assouad dimensions respectively; see \cite{Fra,FY}. 

The following lemma formulates the Assouad spectrum in terms of capacities $C_r^n$ defined using  the kernel $\phirs{r}{n}(x)=\min\big\{1,(r/|x|\big)^n\big\}$ from \eqref{kerpro}.

\begin{lemma}\label{asscap}
For a compact $E\subset \R^n$ and $\theta\in(0,1)$,
\be\label{asscapform}
\das^\theta E = \limsup_{r\to 0}\frac{\sup_{z\in \R^n} \log C_r^n (E \cap B(z, r^\theta))}{(1-\theta) \log (1/r)}.
\ee 
\end{lemma}
\begin{proof}
The Assouad spectrum may be written in the form
$$ \das^\theta E = \limsup_{r\to 0}\frac{\sup_{z\in R^n} \log N_r (E \cap B(z, r^\theta))}{(1-\theta) \log (1/r)}$$ 
for $\theta\in(0,1)$, see \cite{FH}. Replacing $E$ by  $E \cap B(z, r^\theta)$ in \eqref{equivnc} gives \eqref{asscapform}.
\end{proof}

\subsection{The sequence property for the Assouad spectrum}\label{spad}

\begin{theorem}\label{secpropas}
The Assouad spectrum $\das^\theta$ has the sequence property for each $\theta\in(0,1)$.
\end{theorem}

\begin{proof}
The proof proceeds in a similar way to the earlier checks for the sequence property. Let $E\subset \R^n$ be compact  with $\das^\theta E=s>0$.  Let $x\in E$ be a dimension point for $\das^\theta E$ which exists by Lemma \ref{fullballpoint}. For all $j\in \N$ let $E_j = E\cap B(x,2^{-j}) $  so that
$\das^\theta E_j=s$. By \eqref{asscapform} there exists $r_j \in (0, 2^{-j})$ and $z_j\in E_j$ such that 
$$\frac{\log C_{r_j}^n (E_j \cap B(z_j, r_j^\theta))}{(1-\theta) \log (1/r_j)}\geq  s - {\textstyle \frac{1}{j}}. $$
By Lemma \ref{finiteapprox} there is a finite set $P_j\subset E_j \cap B(z_j, r_j^\theta)$ satisfying
$C_{r_j}^n(P_j)\geq\tfrac12 C_{r_j}^n(E_j \cap B(z_j, r_j^\theta))$.
Then $ \bigcup_{j=1}^\infty (P_j\setminus \{x\})$ may be enumerated as a sequence $(a_k)$ such that $a_k\to x$.
Using the monotonicity of capacity, 
\begin{align*}
\das^\theta(a_k) = \das^\theta((a_k)\cup \{x\})
& \geq \limsup_{j\to \infty}\frac{\log C_{r_j}^n (((a_k) \cup \{x\})\cap B(z_j, r_j^\theta))}{(1-\theta) \log (1/r_j)}\\
&\ge \limsup_{j\to\infty}\frac{\log C_{r_j}^n(P_j)}{(1-\theta) \log (1/r_j)}
\ge s.
\end{align*}
The opposite inequality follows from monotonicity as $(a_k) \subset E$.
\end{proof}

As with the earlier dimensions considered, the sequence guaranteed by Theorem \ref{secpropas} may be constructed to converge to any desired dimension point of $E$.

\subsection{The strong sequence property for the Assouad spectrum}\label{sspad}

The proof of the strong sequence property for the Assouad spectrum defined in \eqref{asscapform} has a similar structure to Theorem \ref{ubp} but with the supremum over $z\in \R^n$ coming into play.

\begin{theorem}\label{ssas}
The Assouad spectrum $\das^\theta$ has the strong sequence property for each $\theta\in(0,1)$.
\end{theorem}

\begin{proof}
Let $E \subset \R^n$ be compact  with $\das^\theta E =s>0$ and let $t\in (0,s)$. We seek a convergent sequence in $E$ with Assouad spectrum at $\theta$ equal to $t$.
By Lemma \ref{fullballpoint} there exists a dimension point $x\in E$. 
For each $j$ let $E_j =   E\cap B(x,2^{-j})$ so  $\das^\theta{E_j}=s$ by \eqref{findiff}. Thus by \eqref{asscapform}

$$\limsup_{r\to 0}\frac{\sup_{z\in \R^n} \log C_r^n (E_j   \cap B(z, r^\theta))}{(1-\theta) \log (1/r)} = s $$
so we may choose $r\in (0,1)$ such that 
$$  r^{(1-\theta)t}\sup_{z\in \R^n}  C_{r}^n (E_j   \cap B(z, r^\theta))>6 .$$ By Lemma \ref{finiteapprox} there is a finite set $H_j \subset E_j   \cap B(z, r^\theta)$ such that 
$$  r^{(1-\theta)t}\sup_{z\in \R^n}  C_{r}^n (H_j   \cap B(z, r^\theta))>3 .$$
As $C_r^n (\{y\}) = 1$ for each singleton $y$,  removing any single point from the finite set $H_j$ reduces $\sup_{z\in \R^n}C_r^n (H_j   \cap B(z, r^\theta))$ by at most 1, using the subadditivity of $ C_r^n$. Thus by repeatedly removing points we may obtain a finite set $P_j \subset H_j$ such that 
$$2< \sup_{0<r<1} r^{(1-\theta)t}\sup_{z\in \R^n}  C_r^n (P_j   \cap B(z, r^\theta))\leq 3. $$
that is 
$$C_r^n (P_j   \cap B(z, r^\theta))\leq  3r^{-(1-\theta)t} \quad \text{for all }0<r<1\ \  \text{and all 
}\ {z\in \R^n} $$
and
\be\label{lwrest} 2 {r_j}^{-(1-\theta)t}< C_{r_j}^n (P_j   \cap B(z_j, {r_j}^\theta))\ \ \text{for some }0<r_j<1 \ \ \text{and all}  z_j\in \R^n.
\ee
Define
$$
P=\bigcup_{j=1}^\infty P_j \setminus\{x\}.
$$
Since each $P_j \subset B(x,2^{-j})$ is finite, $P$ has a single accumulation point at $x$ so $P$ may be enumerated as a sequence convergent to $x$.

By monotonicity and \eqref{lwrest},
$$
 2 {r_j}^{-(1-\theta)t} <C_{r_j}^n (P_j   \cap B(z_j, {r_j}^\theta)) \leq C_{r_j}^n ((P\cup \{x\})  \cap B(z_j, {r_j}^\theta)),
$$
so $\das^\theta P\geq t$ by \eqref{asscapform}.

For the opposite inequality, let $r>0$, and set 
$$
J=\left\lceil\log_2(1/r)\right\rceil.
$$
Since $\bigcup_{j\geq J+1}P_j \subset B(x,2^{-J-1})$ and $|B(x,2^{-J-1})| \le 2^{-J}\le r$,
subadditivity gives
\begin{eqnarray*}
 C_r^n (P \cap B(z, r^\theta)) &\leq 
 \sum_{j=1}^J C_r^n (P_j \cap B(z, r^\theta))+C_r^n(B(x,2^{-J-1})) \\
&\leq\sum_{j=1}^J  3r^{-(1-\theta)t} +1
\leq3 J r^{-(1-\theta)t}+1
\end{eqnarray*}
for all $z \in \R^n$.
By \eqref{boxprofiles}, $\das^\theta P\leq t$.

\end{proof}

\section{Nested families of  sequences}
\setcounter{equation}{0}
\setcounter{theorem}{0}
In Sections 3-5 we obtained the strong sequence property for a variety  of dimensions $\dim$, showing that given a compact set $E$, for every $t\in (0, \dim E]$ there is a convergent sequence $(a_i)$ in $E$ such that $\dim (a_i)=t$. So far we have obtained such sequences independently for each such $t$.

We now show that we can find a continuum of sequences of dimensions $0<t\leq \dim E$ that is nested in the sense that each sequence is a subsequence of those of larger dimension. The proof  depends only on the strong sequence property and not on any particular definition of $\dim$, and is valid in metric spaces as well as  $\R^n$.

\begin{theorem}
Let  $(X,d)$ be a metric space and let  $\dim$ be a dimension on subsets of $X$ that is finitely stable, monotonic and satisfies the strong sequence property.  Let $ E \subset X$ be compact with $\dim E =s >0$. Then there is a point $x\in E$ and a convergent sequence  $(a_i)_{i\in \N}\subset E$ such that $a_i \to x$ and  $\dim (a_i)_{i\in \N} = s$. Moreover, for each $t \in (0,s]$ there exists an infinite set of indices $I(t) \subset \N$, with $I(s) = \N$, such that $I(t) \subset I(u)$ if $t \leq u$,  with $\dim (a_i)_{i\in I(t)} = t$. In particular $(a_i)_{i\in I(t)}$ is a subsequence of $(a_i)_{i\in I(u)} $ if $0<t\leq u \leq s$.
\end{theorem}

\begin{proof}
By the sequence property, there exists a  point $x\in E$  and a sequence $(a_{i})_{i\in \N} \subset E$ with $a_i\to x$ such that $\dim  (a_{i})_{i\in \N}  = s$. We may assume that $a_i\neq x$ for all $i \in \N$ and that the $a_i$ are distinct points of $E$. We consider subsequences of $(a_{i})_{i\in \N}$.  

Let $\mathcal{Q}_m = \{{js}/{2^m} : j = 1,...,2^m\} $ for each integer $m\geq 0$.
We use induction to construct finite families of index sets  $\{I(t)\subset \N: t\in \mathcal{Q}_m\}$ with the desired properties for each $m$, and then use the density of  $ \bigcup_{m=0}^\infty\mathcal{Q}_m$ in $[0,s]$ to extend this to all $0<t \leq s $. 

For $m \geq 0$ let ${\rm P}_m$ be the statement: there exists a family of $2^m$ index sets $\{I(t): t\in \mathcal{Q}_m\}$ such that  $\dim (a_i)_{i\in I(t)}= t$ for each $t\in \mathcal{Q}_m$ and with $I(t)\subset I(u)$ for  $\ 0<t\leq u, \ t,u \in \mathcal{Q}_m $. Then  ${\rm P}_0$ is just the statement that $\dim  (a_{i})_{i\in I(s)}  = s$ as above, where we set $I(s) =\N$..

Assume inductively that ${\rm P}_m$ holds for some $m \geq 0$. Let ${js}/{2^{m+1}} \in \mathcal{Q}_{m+1}$ where $1\leq j \leq 2^{m+1}$. There are three cases.
\medskip

(1) If $j$ is even then ${js}/{2^{m+1}} \in \mathcal{Q}_{m}$ so  the index set $I( js/2^{m+1})$ has been specified by the induction assumption ${\rm P}_m$.
\medskip

(2) If $j=1$ then applying the strong sequence property to the set $(a_i)_{i\in I(s/2^{m})}\cup\{x\}$ gives a subsequence (discarding $x$ if necessary) of terms identified by some set of indices  $I(s/2^{m+1}) \subset I(s/2^{m})$, with 
$\dim  (a_{i})_{i\in I(s/2^{m+1})}  = s/2^{m+1}$.
\medskip

(3)  If $j \geq 3$ is odd then $t= {js}/{2^{m+1}}$ lies midway between two consecutive $u,v \in\mathcal{Q}_{m}$; thus  $u<t<v$.
 By ${\rm P}_m$ there are index sets $I(u) \subset I(v) $  such that $\dim (a_{i})_{i\in I(u)}  =u$ and $\dim (a_{i})_{i\in I(v)}  =v$. Applying the strong sequence property to $(a_{i})_{i\in I(v)} \cup \{x\}$ there is an index set  $I'(t)\subset I(v)$ such that $\dim (a_{i})_{i\in I'(t)}  =  t$. Setting $I(t)   = I'(t) \cup I(u)$  ensures that $I(u)\subset I(t)\subset I(v)$ with $\dim (a_{i})_{i\in I(t)} = \max\{t,u\} = t$  by the finite stability of $\dim$. 
 
 \medskip

Proceeding in this way for all $1 \leq j \leq 2^{m+1}$ gives a nested family of index sets $\{I(t): t\in \mathcal{Q}_{m+1}\}$  with  $I(t) \subset  I(u)$ if $t\leq u$ and with   $\dim (a_i)_{i\in I(t)}= t$ for each $t\in \mathcal{Q}_{m+1}$, which establishes the statement ${\rm P}_{m+1}$.

Setting $\mathcal{Q} = \bigcup_{m=0}^\infty\mathcal{Q}_m$ gives a family of index sets $\{I(t): t\in \mathcal{Q}\}$  with $I(t) \subset  I(u)$ if $ t\leq u$ and $\dim (a_i)_{i\in I(t)}= t$ for each $t\in \mathcal{Q}$.
The set $\mathcal{Q}$ is dense in $[0,s]$. For $t \in (0,s)\setminus \mathcal{Q}$ define  $I(t) = \bigcup_{u<t} I(u)$, so the nested property   $I(t) \subset  I(u)$ if $ t\leq u$ is retained. 
Moreover, if $u<t<v$ with $u,v \in \mathcal{Q}$, then $ u = \dim(a_i)_{i\in I(u)} \le \dim(a_i)_{i\in I(t)} \le \dim (a_i)_{i\in I(v)} =v$ by monotonicity of $\dim$. Taking $u,v \in \mathcal{Q}$ arbitrarily close to $t$ gives that $ \dim(a_i)_{i\in I(t)}= t$.  Thus we have obtained a nested family $\{(a_i)_{i\in I(t)}: 0<t \leq s\} $ of subsequences of  $(a_i)_{i\in \N} \subset E$ with $\dim (a_i)_{i\in I(t)}=t$, as desired.
\end{proof}

\section{Simultaneous representation by sequences}
\setcounter{equation}{0}
\setcounter{theorem}{0}

It is natural to ask is whether, given a compact set $E$, one can find a single convergent sequence $(a_k) \subset E$ with $\dim (a_k) =\dim E$ simultaneously for two or more definitions of dimension $\dim$. In general,  unless the definitions  have a common dimension point, this is not possible. We give three examples to illustrate this and then show that for many sets $E$ simultaneous representation is possible in a strong sense.

The following construction gives a set $E$ such that, in particular, no convergent sequence can witness the intermediate dimensions ${\dim}_{1/4} E$  and ${\dim}_{3/4} E$ simultaneously (omission of the overbar in the examples means that the dimension upper limit is actually the limit).

\begin{example}{\rm (Intermediate dimensions)}\label{eg1}
There exists a compact  $E \subset [0,3]$ such that for every convergent sequence
$(a_k)_{k}\subset E$, 
$$\overline{\dim}_\theta (a_k)_{k} <{\dim}_\theta E$$
 either for all $0<\theta<\frac12$ or for all $\frac12<\theta\leq 1$. 
\end{example}

\begin{proof}
Let $E_1\subset [0,1]$ be a compact set such that
$$ \dh E_1=\db E_1 =\textstyle{\frac12}, $$
so ${\dim}_\theta E_1 =\textstyle{\frac12}$ for all $\theta\in [0,1]$;  the middle-half Cantor set is such a set.
Let
$$ E_2:=\{2+n^{-1/2}:n\in\mathbb N\}\cup\{2\}\subset [2,3].$$
Then
$
{\dim}_\theta E_2 =\frac{2\theta}{2\theta+1}$
 for all $\theta\in(0,1]$, see \cite{Fal2,FFK}.
Let
$
E=E_1\cup E_2.
$
By finite stability,
$$
{\dim}_\theta E
=
\max\Big\{\frac12,\frac{2\theta}{2\theta+1}\Big\}.
$$
If $(a_k)_{k}\subset E$ is a convergent sequence with $a_k \to x \in E$, then either $x \in E_1$ for all sufficiently large $k$ in which case by \eqref{cutseq},
$$\textstyle{\overline{\dim}_\theta (a_k)\leq {\dim}_\theta E_1 = \frac12 <  \frac{2\theta}{2\theta+1} ={\dim}_\theta E}\quad \text{ if } \frac12<\theta\leq 1,$$
or $x \in E_2$ so
$$\textstyle{\overline{\dim}_\theta (a_k)\leq {\dim}_\theta E_2 \leq \frac{2\theta}{2\theta+1}< {\textstyle \frac12}={\dim}_\theta E}\quad \text{ if } 0<\theta <\frac12.$$
\end{proof}

A similar approach provides an example of a set $E$ for which, in particular, no sequence can witness Assouad spectrum values $\das^{1/4}E$  and $\das^{3/4}E$ simultaneously.

\begin{example}{\rm (Assouad spectrum)}\label{eg3}
There exists a compact set $E \subset [0,3]$ such that for every convergent sequence $(a_k)_k \subset E$,
$$\das^{\theta}(a_k)_k < \das^{\theta}E$$
either for all $0<\theta<\frac12$ or for all $\frac12<\theta<1$.
\end{example}

\begin{proof}
Let $0<s<1$ and let $E_1\subset [0,1]$ be an $s$-Ahlfors regular compact set, for example a self-similar set satisfying the strong separation condition. By \cite[Section 6.4]{Fra}
$  \das^\theta E_1=s$ for all $\theta\in(0,1).$
By the characterisation of admissible Assouad spectra \cite{Rut}, there exists a compact $E_2\subset [2,3]$ such that
$ \das^\theta E_2= \min\{1,s/2(1-\theta)\}$ for all $\theta\in(0,1)$.
Setting   $E=E_1\cup E_2$, 
$$ \das^\theta E  = \max\{\das^\theta E_1,\das^\theta E_2\}
    =  \max\big\{s,\min\{1,s/2(1-\theta)\}\big\}
$$
by finite stability. In particular,
$$
    \das^\theta E=s
    \ \text{ for } 0<\theta<\textstyle{\frac12} \quad \text{ and }\quad 
 \das^\theta E=\min\{1,s/2(1-\theta)\}>s
    \  \text{ for }\textstyle{\frac12}<\theta<1.
$$
Let $(a_k) \subset E$ with $a_k \to x \in E$. Then either  $x \in E_1$ so $a_k \in E_1$ for all sufficiently large $k$ and  by \eqref{cutseq} 
$$\das^{\theta}(a_k)\leq\das^{\theta}E_1
    =s<\min\{1,s/2(1-\theta)\}=\das^{\theta}E\quad \text{ if } \textstyle{\frac12}<\theta<1,$$
or $x \in E_2$, so  similarly  
    $$\das^{\theta}(a_k)\leq\das^{\theta}E_2 =\min\{1,s/2(1-\theta)\}<s =\das^{\theta}E \quad \text{ if } 0<\theta <\textstyle{\frac12}.
$$
\end{proof}

We next  construct a subset of $\R^2$ for which no convergent sequence can witness both the box dimension of the set and that of its projections onto lines. This could equally well be expressed in terms of dimension profiles, recalling that,  for $F \subset \R^2$,  $\dub^2 F = \dub F$ and $ \dub^1 F = \dub\,{\pi_\alpha}F$ for almost all $\alpha \in (-\pi, \pi],$ where $\pi_\alpha$ denotes orthogonal projection from $\R^2$ onto the line in direction $\alpha$.

\begin{example}{\rm (Projections and dimension profiles)}\label{eg2}
There exists a compact $E \subset \R^2$ such that for every convergent sequence
$(a_k)_{k}\subset E$ either 
$$\dub (a_k) < \db E $$
or
$$ \dub\, {\pi_\alpha}(a_k) <  \db{\pi_\alpha}E  \ \  \text{ for almost all }\alpha \in (-\pi, \pi].$$
\end{example}

\begin{proof}
Let $E_1 \subset \R^2$ be a compact set such that 
$$\db E_1 =  \db {\pi_\alpha}E_1 =\textstyle{\frac34}$$ 
for all $\alpha$, for example $E$ could be a strongly separated self-similar set with dense rotations. Let $E_2 \subset \R^2$ be  compact and disjoint from $E_1$ such that 
$$\db E_2 =  1 \text{ and } \db {\pi_\alpha}E_2 =\textstyle{\frac23}$$ 
for almost all $\alpha$; such a set exists as the extreme case of \eqref{boxbounds} taking $n=2$ and $m=1$, see \cite{FalCap,FH,Jar}.
Then setting $E=E_1\cup E_2$, by finite stability, 
$$ \db E = \max\{\textstyle{\frac34},1\} =1 \text{ and  }  \db {\pi_\alpha}E= \max\{\textstyle{\frac34},\textstyle{\frac23}\}= \textstyle{\frac34}.$$
As before, let $(a_k)\subset E$ be a convergent sequence with $a_k \to x\in E$.
If $x \in E_1$ then $a_k \in E_1$ for sufficiently large $k$, so $\dub (a_k) \leq \frac34 < 1= \db E$. Similarly, if $x \in E_2$ then 
$\dub {\pi_\alpha}(a_k) \leq \frac23 < \frac34=  \db {\pi_\alpha}E$ for almost all $\alpha$.
\end{proof}

Examples \ref{eg1}-- \ref{eg2} showed that if a set has no common dimension point for two definitions of dimension, there need not be a sequence that witnesses both definitions simultaneously. 
However, it may be possible to find a sequence that witnesses several different definitions of dimension if a set has  a common dimension point for  these dimensions. The following lemma notes that given countably many sequences with a common limit, there exists a sequence that contains the `tail' of each of these sequences.

\begin{lemma}\label{ctble}
Let  $(X,d)$ be a metric space and let $x\in X$. For each 
$j\in\mathbb{N}$ $($or for $j \in \{1,2,\ldots,n\})$, let $(a^{(j)}_k)_{k}$ be a sequence with $a^{(j)}_k \to x$ and such that $(a^{(j)}_k)\neq x$ for all $j\in \N$ and $k\in \N$.
Then there exists a sequence $(a_i)_{i}$ with $a_i \to x$ and $(a_i)_{i}\neq x$ for all $i\in \N$ such that 
\medskip

$(i)$ $(a_i)_{i} \subset \bigcup_{j\in \N}\bigcup_{k\in \N} \{a^{(j)}_k\}$
\medskip

\noindent and
\medskip

$(ii)$ for all $j\in \N$ there is a number $k(j) \in \N$ such that $(a^{(j)}_k)_{k\geq k(j)} \subset \{a_i\}_{i\geq 1}$.
\end{lemma}
 
\begin{proof}
For each $j\in \N$ let 
$$k(j) = \min\{i: a_k^{(j)} \in B(x,2^{-j}) \text{ for all } k\geq i\}.$$
Let $A = \bigcup_{j\in \N} \{ a_k^{(j)}: k\geq k(j)\}$. Since only finitely many points of $A$ lie outside $B(x,2^{-j}) $ for each $j$, the set $A$ is a countable collection of points with  a single accumulation point $x$, so we may order the points of $A$ as a sequence $(a_i )_i$ convergent to $x$. 
\end{proof}

We may  apply Lemma \ref{ctble} to dimensions of sequences.

\begin{proposition}\label{cor2}
Let  $E \subset X$. Let $\dim^{(j)}$ be a finite or countable collection of dimension definitions that all finitely stable, have the finite set property and are such that $\dim^{(j)}E >0$. If all the $\dim^{(j)}$ have the sequence property yielding sequences with a common limit point $x\in E$ then there is a sequence $(a_i)_i$ with $a_i \to x$ such that $a_i \neq x$ for all $i$ and   $\dim^{(j)}(a_i)_i = \dim^{(j)}E$ for all $j$.
\end{proposition}

\begin{proof}
For each $j$ there is a sequence $(a^{(j)}_k)_{k}\subset E$ with $a^{(j)}_k \neq x$ and  $a^{(j)}_k \to x$ for all $j\in \N$ and $k\in \N$, and $\dim^{(j)}(a_k^{(j)})_k = \dim^{(j)}E $. By Lemma \ref{ctble} there is a sequence $(a_i)_{i} \subset E$ with $a_i\to x$ and numbers $k(j) \in \N$ such that $(a^{(j)}_k)_{k\geq k(j)}\subset \{a_i\}_{i}$. Then for each $j$
$$\dim^{(j)} E\geq \dim^{(j)} (a_i)_{i} \geq  \dim^{(j)} (a^{(j)}_k)_{k\geq k(j)} = \dim^{(j)} (a^{(j)}_k)_{k\geq 1} = \dim^{(j)} E$$
using \eqref{cutseq}.
\end{proof}

For many well-known fractals, every point of $E \subset X$  is a dimension point for some or all of the dimensions considered in Sections 3-5. This is the case if $E$ is {\it dimension homogeneous} in the sense that $\dim (E\cap B(x,r)) = \dim E$ for all $x\in E$ and $r>0$. 
For the dimensions considered, given a dimension point $x$ there is some sequence in $E$ of full dimension that is convergent to $x$. In particular, if $E\cap B(x,r)$ contains a bi-Lipschitz image of $E$ for all $x\in E$ and $r>0$ then $E$ is  dimension homogeneous; this is the case 
 if $E$ is the attractor of an iterated function system (IFS) of bi-Lipschitz contractions on $\R^n$, including self-similar, self-affine and many other fractal attractors of IFSs or graph-directed IFSs, see \cite{Fal}. We illustrate this with examples relating to intermediate dimensions and dimension profiles.

\begin{corollary}{\rm (Intermediate dimensions)}\label{intsq}
Let $E \subset \R^n$  be a dimension homogeneous compact set and let $x\in E$. Then there is a sequence $(a_i)_{i} \subset E$ such that $a_i \to x$ and $\overline{\dim}_\theta (a_i)_{i} = \overline{\dim}_\theta E$ for all $\theta \in (0,1]$.
\end{corollary}

\begin{proof}
Let $\{\theta_j\}_j$ be a countable dense subset of $(0,1]$. By Theorem \ref{imdsp}, for each $j$ there exists a sequence $(a^{(j)}_k)_{k}\subset E$ with $a^{(j)}_k \to x$ and $\overline{\dim}_{\theta_j }(a^{(j)}_k) = \overline{\dim}_{\theta_j } E$. By Proposition \ref{cor2} there is a sequence $(a_i)_{i}$ with $a_i \to x$ such that 
\be\label{thetaj}
\overline{\dim}_{\theta_j} (a_i) = \overline{\dim}_{\theta_j }E
\ee 
for all $j$. But $\overline{\dim}_{\theta}F$ is continuous in $\theta$ for bounded $F\subset \R^n$, see \cite{FFK}, so \eqref{thetaj} extends by continuity to all $\theta\in (0,1]$.
\end{proof}

In Corollary \ref{intsq} we could take  $E$ to be a Bedford-McMullen self-affine carpet, see \cite{Fra4}. The intermediate dimension function $\theta\mapsto  \overline{\dim}_\theta E$ of such carpets is extraordinarily complicated \cite{BK}. This corollary shows that such complexity of intermediate dimensions can be realised by a single convergent sequence.

We can obtain a similar conclusion for dimension profiles and the dimensions of projections of sets.

\begin{corollary}{\rm (Projections and dimension profiles)}\label{eg4}
Let $E \subset \R^n$  be a dimension homogeneous compact set and let $x\in E$. Then there is a sequence $(a_i)_{i} \subset E$ such that $a_i \to x$ and $\overline{\dim}^m(a_i)_{i} = \overline{\dim}^m E$ for all $ 0<m\leq n$. In particular, for all integers $1\leq m \leq n$,  $\dub\pi_V (a_i) = \dub \pi_V E =  \dub^m E$ for almost all $V\in G(n,m)$, with $\dub^n (a_i) = \dub E$.
\end{corollary}
\begin{proof}
The proof is similar to that of  Corollary \ref{intsq}.
\end{proof}
\bigskip

\begin{center}{\small AI DECLARATION}
\end{center}
The authors did not use AI in any way in producing this article.

\begin{flushleft}
\begin{small}
\medskip

Kenneth Falconer

Mathematical Institute, University of St~Andrews, St~Andrews, Fife, KY16~9SS, UK

{\texttt kjf@st-andrews.ac.uk}
\medskip

Yuyang Liu

Mathematical Institute, University of St~Andrews, St~Andrews, Fife, KY16~9SS, UK

{\texttt cw269@st-andrews.ac.uk}
\end{small}
\end{flushleft}

\end{document}